\documentclass[11pt,reqno,a4paper]{amsart}
\usepackage[T1]{fontenc}
\usepackage{amsmath,amssymb,amsthm,mathtools}
\usepackage[margin=28mm]{geometry}
\usepackage[hidelinks]{hyperref}
\usepackage{xurl}
\usepackage{todonotes}

\numberwithin{equation}{section}
\newtheorem{theorem}{Theorem}[section]
\newtheorem{lemma}[theorem]{Lemma}
\newtheorem{fact}[theorem]{Fact}
\newtheorem{proposition}[theorem]{Proposition}
\newtheorem{corollary}[theorem]{Corollary}

\theoremstyle{definition}

\theoremstyle{remark}

\newcommand{\U}{\mathcal U}
\newcommand{\F}{\mathbb F_2}

\newcommand{\C}{\mathbb C}

\newcommand{\normt}[1]{\lVert #1\rVert_2}
\newcommand{\Bu}{B_{\U}}
\newcommand{\Cu}{C_{\U}}
\newcommand{\ip}[2]{\langle #1,#2\rangle}
\newcommand{\R}{\mathbb{R}}

\DeclareMathOperator{\Ad}{Ad}
\DeclareMathOperator{\Unit}{U}
\newcommand{\cstar}{$\mathrm{C}^*$}
\newcommand{\dminus}{ 
\buildrel\textstyle\ .\over{\hbox{ 
\vrule height3pt depth0pt width0pt}{\smash-} 
}}

\title
{A counterexample to the ultrapower bicommutant conjecture}
\date{}

\begin{document}

\author{Hiroshi Ando}
\address{Department of Mathematics and Informatics, Chiba University, 1-33 Yayoi-cho, Inage, Chiba
263-8522, Japan}
\email{hiroando@math.s.chiba-u.ac.jp}
\thanks{Ando was partially supported by 
Japan Society for the Promotion of Sciences (JSPS) KAKENHI	25K07024}
\author{Isaac Goldbring}
\address{Department of Mathematics\\University of California, Irvine, 340 Rowland Hall (Bldg.\# 400),
Irvine, CA 92697-3875}
\email{isaac@math.uci.edu}
\urladdr{http://www.math.uci.edu/~isaac}

\begin{abstract}
Given a tracial von Neumann algebra $M$ and a nonprincipal ultrafilter $\mathcal{U}$ on $\mathbb{N}$, the ultrapower bicommutant of $M$ is defined to be
$B_{\mathcal{U}}(M) = (M' \cap M^{\mathcal{U}})' \cap M^{\mathcal{U}}$. The hyperfinite II$_1$ factor $R$ satisfies $B_{\mathcal{U}}(R) = R$, and a question of Connes and Takesaki, popularized by Popa, asks whether the equality $B_{\mathcal{U}}(M) = M$ forces $M$ to be amenable. We show that it does not. We construct a countable, residually finite, ICC group $\Gamma$ containing the free group $\mathbb{F}_2$ such that the nonamenable II$_1$ factor $L(\Gamma)$ equals its own ultrapower bicommutant. We also use the dynamical characterization of the Haagerup property to show that every countable nonamenable group with the Haagerup property is a counterexample to a related conjecture of Popa about groups normalizing ultraproduct MASAs. On the other hand, we show that the answer is positive under a model-theoretic hypothesis: if $M$ is a separable II$_1$ factor with $B_{\mathcal{U}}(M) = M$ that has the same three-quantifier theory as $R$ (for instance, if $M$ is elementarily equivalent to $R$), then $M \cong R$.  In particular, for the group $\Gamma$ constructed above, we have that $L(\Gamma)$ does not have the same three-quantifier theory as $R$.
\end{abstract}

\maketitle

\section{Introduction}

Throughout this note, given a tracial von Neumann algebra $(M,\tau)$ and a nonprincipal ultrafilter $\U$ on $\mathbb{N}$, let $M^\U:=(M,\tau)^\U$ denote its tracial ultrapower.  Furthermore, set
\[
 \Cu(M)=M'\cap M^\U,\qquad
 \Bu(M)=\Cu(M)'\cap M^\U .
\]
The inclusion
$M\subset\Bu(M)$ always holds. For the hyperfinite $\mathrm{II}_1$ factor
$R$, the equality $B_\U(R)=R$ is the diagonal case of Connes's
bicommutation observation \cite[Introduction, p age 73]{connes1976classification} (see also \cite[Theorem 2.1(2)]{Popa2014}).
Popa popularized the question of whether the equality $\Bu(M)=M$ implies that $M$ is amenable and attributes this question to Connes and Takesaki in the blog post \cite{popa2021blog}. That the conjecture should have a positive answer is the
diagonal case of \cite[Conjecture~2.3.1]{Popa2014} and also appears as
\cite[Problem~41]{elayavalli202550}.

In this paper, we provide the following counterexample to this conjecture:

\begin{theorem}\label{thm:main}
There is a countable, residually finite, ICC group $\Gamma$ containing
$\F$ as a retract such that, setting $M=L(\Gamma)$, we have: for every nonprincipal ultrafilter $\U$ on $\mathbb N$
and every $x\in M^\U$, there is a symmetry $v\in \Cu(M)$ such that
\[
                 \normt{[v,x]}=\normt{x-E_M(x)}.
\]
In particular, we have $\Bu(M)=M$ although $M$ is not amenable.
\end{theorem}

Based on \cite[Theorem 2.2(1)]{Popa2014}, Popa also conjectured that a countable group $H$ must be amenable if it normalizes an
ultraproduct maximal abelian subalgebra (MASA) $A\subset\mathcal M$, acts freely on $A$,
and satisfies $(H'\cap A)'\cap\mathcal M=A\vee H$ ( see \cite[Conjecture 2.3.3]{Popa2014}). Here,
$A\vee H$ denotes the von Neumann algebra generated by $A$ and the implementing
unitaries. Also, for an action $\alpha$ on the abelian algebra $A$, freeness means
that, for each $g\ne e$, the only projection $p\in A$ with
$pa=p\alpha_g(a)$ for every $a\in A$ is $p=0$.

Here, we show that in fact any countable nonamenable group with the Haagerup property (such as any countable nonabelian free group) admits such an action and is thus a counterexample to Popa's conjecture.

\begin{theorem}\label{thm:cartan}
Let $H$ be a countably infinite group with the Haagerup property.  Then there exists a free, mixing, probability measure preserving (pmp) action $H\curvearrowright(X,\mu)$
with the following property: Set $D=L^\infty(X)$ and $N_X=D\rtimes H$. For every nonprincipal
ultrafilter $\U$ on $\mathbb N$, set
\[
   A=D^{\U},\qquad \mathcal M=N_X^{\U},\qquad
   P_H=A\vee\{u_g:g\in H\},
\]
where $u_g$ is the diagonal copy of the implementing unitary. Then $A$ is a MASA in
$\mathcal M$ and $H$ normalizes $A$ and acts freely on it. For each $x\in\mathcal M$,
there is a symmetry $v\in H'\cap A$ such that
\[
      \|[v,x]\|_2^2=2\|x-E_{P_H}(x)\|_2^2 .
\]
In particular $(H'\cap A)'\cap\mathcal M=P_H$.
\end{theorem}

Here and throughout this paper, for each von Neumann subalgebra $D$ of a finite tracial algebra, $E_D$
denotes the trace-preserving conditional expectation and also its
extension to the orthogonal projection onto $L^2(D)$.

In the final section of the paper, we return to the original II$_1$ factor formulation of the ultrapower bicommutant problem and show that its conclusion does indeed hold under an additional model-theoretic assumption:

\begin{theorem}\label{thm:popamodeltheory}
Suppose that $M$ is a separable II$_1$ factor such that $\Bu(M)=M$ and such that $M$ is elementarily equivalent to $R$.  Then $M\cong R$.
\end{theorem}

In fact, we do not use the full strength of the assumption that $M$ and $R$ are elementarily equivalent but merely that there exists a \emph{downward $\Sigma_2$-embedding} of $M$ into $R^\U$; we explain the meaning of this hypothesis in the final section.  In particular, it will follow that if $\Bu(M)=M$ and $M$ has the same three-quantifier theory as $R$, then $M\cong R$.  In particular, for the group $\Gamma$ constructed in Theorem \ref{thm:main}, $L(\Gamma)$ does not have the same three-quantifier theory as $R$.

While completing a preliminary draft of this paper, the authors became aware of another solution to the ultrapower bicommutant conjecture due to Ma \cite{ma2026ultrapower}; that paper does not address the group version of the conjecture nor does it contain our model-theoretic result (Theorem \ref{thm:popamodeltheory}).

\section*{Declaration of AI Usage}

The results obtained in this paper were obtained through conversations with ChatGPT Astra 6.2 in the middle of November.  The presentation in this paper is due to the authors and every effort has been made to make the ideas behind the proofs as intuitive and understandable as possible.  

\section{Proof of Theorem \ref{thm:main}}
\label{sec:counter}

In this section, we prove Theorem \ref{thm:main}.  We motivate the construction of the group $\Gamma$ by establishing a sufficient criterion for the conclusion of Theorem \ref{thm:main} to hold.  First, a bit of notation:  for a group $\Gamma$, we write $\lambda(g)\in \Unit(\ell^2(\Gamma))$ for the left regular unitary of $g$; if $x\in L(\Gamma)$, we write
$\widehat x(g)=\tau(\lambda(g)^*x)$ for the Fourier coefficient of $x$ at $g$.

\begin{proposition}\label{prop:sufficient}
Suppose that $\Gamma$ is a countable group for which there is a sequence $(f_m)_{m\in \mathbb{N}}$ of elements of $c_0(\Gamma)$ satisfying the following:  
\begin{enumerate}
    \item $0\leq f_m\leq 1$ for each $m\in \mathbb{N}$.
    \item $\lim_m f_m(g)=1$ for each $g\in \Gamma$.
    \item Given $m\in \mathbb{N}$ and a finite set
$S\subset\Gamma$,
there is a symmetry $v\in L(\Gamma)$ such that, for every $y \in \mathbb{C}\Gamma$ with
  $\operatorname{supp}(y) \subseteq S$, we have $$
 \|[v,y]\|_2^2=\sum_g |\widehat y(g)|^2(1-f_m(g)).$$
\end{enumerate}
Then the conclusion of Theorem \ref{thm:main} holds.
\end{proposition}

\begin{proof}
Fix $x\in M^\U$ and write $x-E_M(x)=(x_n)_\U$.  Set $\delta=\lim_{\U}\|x_n\|_2$. For each $g\in\Gamma$, we have
\[
    \lim_{\U}\widehat x_n(g)
    =\tau\bigl(\lambda(g)^* E_M(x-E_M(x))\bigr)=0.
\]
For each fixed $m$, we claim that
\begin{equation}\label{eq:c0}
             \lim_{\U}\sum_g f_m(g)|\widehat x_n(g)|^2=0.
\end{equation}
To see this, set $K:=\sup_n\|x_n\|_2^2$ and fix $\varepsilon>0$; choose a finite set $F\subseteq \Gamma$ so that
$f_m(g)\le\varepsilon$ for all $g\notin F$. Then
$$\lim_\U \sum_g f_m(g)|\widehat x_n(g)|^2\leq K\varepsilon +\lim_\U \sum_{g\in F}f_m(g)|\widehat x_n(g)|^2=K\varepsilon.$$  Since $\varepsilon$ was arbitrary, this proves the claim.

We next choose a sequence $(m(n))_{n\in \mathbb{N}}$ such that $\lim_\U m(n)=\infty$ and such that \eqref{eq:c0} still holds with
$m$ replaced by $m(n)$. To see that this is possible, for each $k\geq 0$, let $W_k$ be the set of $n\ge k$ for which $\sum_g f_m(g)|\widehat x_n(g)|^2<1/(k+1)$ for all $m=0,\ldots,k$.  By the previous paragraph, these sets belong to $\U$. Moreover, it is clear that $W_k\supseteq W_{k+1}$.  For $n\in W_0$, set $m(n)=\max\{k\le
n:n\in W_k\}$; for $n\notin W_0$, set $m(n)=0$.  For $n\in W_k$, we have that $m(n)\ge k$ and $\sum_g f_{m(n)}(g)|\widehat x_n(g)|^2<1/(m(n)+1)\leq 1/(k+1)$.  It follows that this sequence $(m(n))_{n\in \mathbb{N}}$ is as desired.

Next, for each $n\in \mathbb{N}$, take $y_n\in\mathbb
C\Gamma$ such that $\|x_n-y_n\|_2<1/(n+1)$.  Since $0\leq f_{m(n)}\leq 1$, Cauchy-Schwarz implies that 
$$\lim_\U \sum_g f_{m(n)}(g)|\widehat y_n(g)|^2=0.$$

Now take a sequence $S_0\subseteq S_1\subseteq S_2 \subseteq \cdots$ of finite subsets of $\Gamma$ such that $\Gamma=\bigcup_n S_n$.  Apply condition (3) to $m(n)$ and $S_n\cup \operatorname{supp}(y_n)$,
obtaining a symmetry $v_n\in M$.  It follows that
$v:=(v_n)_{\U}\in \Cu(M)$. Also, we have
\[
    \lim_{\U}\|[v_n,y_n]\|_2^2
    =\lim_{\U}\left(\|y_n\|_2^2-
         \sum_g f_{m(n)}(g)|\widehat y_n(g)|^2\right)=\delta^2 .
\]
Since $|\|[v_n,x_n]\|_2- \|[v_n,y_n]\|_2|\leq 2/(n+1)$, we have that $\lim_\U \|[v_n,x_n]\|_2=\delta$.  Consequently, we have
$$\|[v,x]\|_2=\|[v,x-E_M(x)]\|_2=\lim_{\U} \|[v_n,x_n]\|_2=\delta=\|x-E_M(x)\|_2,$$
as desired.
\end{proof}

We next proceed to describe a group which admits such a sequence of functions.  To explain how we do this, suppose that our group $\Gamma$ is the increasing union of a sequence $(G_m)_{m\in \mathbb{N}}$ of subgroups satisfying the following properties:
\begin{enumerate}
    \item[(G1)] $G_0=\F$.
    \item[(G2)] There is a retraction $r:\Gamma\to \F$.
    \item[(G3)] $[G_{m+1}:G_m]<\infty$ for all $m\in \mathbb{N}$.
    \item[(G4)] $N_m:=\ker(r|G_m)$ is finite for each $m\in \mathbb{N}$.
\end{enumerate}

Let $f_m:\Gamma\to \mathbb{R}$ be the function defined by
\[
       f_m(g)=\mathbf1_{G_m}(g)\exp(-|r(g)|/(m+1)).
\]
We note that $f_m\in c_0(\Gamma)$.  Indeed, for each $L$, the set of $g\in G_m$ with $|r(g)|\le L$ has at most
$|N_m|$ times the cardinality of the radius-$L$ ball in $\F$. For fixed $g$, we have $g\in G_m$ for all large
$m$, whence $\lim_m f_m(g)=1$.

Let $B_d$ denote the finite group of real signed permutation matrices on $\mathbb R^d$, otherwise known as the hyperoctahedral group $\mathbb{Z}_2 \wr S_d$.  An element of $B_d$ can be viewed as a linear operator $P$ on $\mathbb{R}^d$ determined by the condition $Pe_i=(-1)^{\nu_i}e_{\pi(i)}$, where $\pi\in S_d$ and $\nu_i\in \{0,1\}$.

\begin{lemma}\label{lem:model}
Suppose that $\Gamma$ satisfies conditions (G1)-(G4).  Given $m\in \mathbb{N}$ and a finite $S\subset\Gamma$, choose $j\ge m$ with $S\subset G_j$. Then there are
$d\geq 1$, a homomorphism $\sigma:G_j\to B_d$, and a real unit vector $\xi$ such that, for all $g\in S$, we have
\[
            \langle\xi,\sigma(g)\xi\rangle=f_m(g).
\]
\end{lemma}

\begin{proof}
If $S=\emptyset$, there is nothing to prove, so we may assume $S\ne\emptyset$.
Set
\[
t=e^{-1/(m+1)}\in(0,1),\qquad L=\max\left(\max_{g\in S}|r(g)|,1\right),
\]
so that $f_m(g)=\mathbf1_{G_m}(g)\,t^{|r(g)|}$.

Since $\F$ is residually finite, we may choose a finite group $Q$ and a surjective homomorphism $\kappa\colon\F\to Q$ such that, if $u$ is a nonempty reduced word with $|u|\le L$, then $\kappa(u)\ne1$.  For $u\in\F$ and $q\in Q$, write $uq$ for $\kappa(u)q$.

Let $a$ and $b$ denote the free generators of $\F$.  Let $E$ be the set of subsets of $Q$ of the form $\{q,aq\}$ or $\{q,bq\}$ with $q\in Q$.
Since $\kappa(a),\kappa(b)\ne1$, each of these has exactly two elements.  In other words, these sets are the undirected edges of the Cayley graph of $Q$ with respect to the generators $\kappa(a)$ and $\kappa(b)$ of $Q$.
For $s\in\{a,b\}$, we have $\{q,s^{-1}q\}=\{s^{-1}q,\,s(s^{-1}q)\}$.
Hence $\{q,xq\}\in E$ for every letter $x$ and every $q\in Q$.

Set $\Omega:=\{\pm1\}^E$ and fix $\varepsilon\in\Omega$.
We define a homomorphism $\rho_\varepsilon\colon\F\to B_{|Q|}$ by defining, for $s\in\{a,b\}$, $\rho_\varepsilon(s)$ on $\ell^2_\R(Q)$ by
\[
\rho_\varepsilon(s)\,\delta_q=\varepsilon(\{q,sq\})\,\delta_{sq}.
\]
It follows easily that $\rho_\varepsilon(x)\,\delta_q=\varepsilon(\{q,xq\})\,\delta_{xq}$ for every $x\in \{a^{\pm 1},b^{\pm 1}\}$.

Now let $w=x_1x_2\cdots x_k$ be a reduced word, with letters $x_i$ and $k=|w|\le L$.
For $q\in Q$, define
\[
q_0=q,\qquad q_i=x_{k-i+1}\,q_{i-1}\quad(1\le i\le k).
\]
Thus $q_i=u_iq$, where $u_i=x_{k-i+1}\cdots x_k$ is the suffix of $w$ of length $i$ ($u_0$ being the empty product), and $q_k=wq$.
The operator $\rho_\varepsilon(w)=\rho_\varepsilon(x_1)\cdots\rho_\varepsilon(x_k)$ acts on $\delta_q$ by first applying $\rho_\varepsilon(x_k)$, then $\rho_\varepsilon(x_{k-1})$, and so on.
It follows that
\[
\rho_\varepsilon(w)\,\delta_q=\Bigl(\prod_{i=1}^{k}\varepsilon\bigl(e_i(q)\bigr)\Bigr)\,\delta_{wq},
\qquad e_i(q)=\{q_{i-1},q_i\}\in E .
\]
Let $\eta=|Q|^{-1/2}\sum_{p\in Q}\delta_p$, a unit vector in $\ell^2_\R(Q)$.
Since $\ip{\eta}{\delta_p}=|Q|^{-1/2}$ for every $p$, we have
\begin{equation}\tag{2a}
\ip{\eta}{\rho_\varepsilon(w)\eta}=\frac{1}{|Q|}\sum_{q\in Q}\ \prod_{i=1}^{k}\varepsilon\bigl(e_i(q)\bigr).
\end{equation}
(Note that this formula still holds when $k=0$.)

By the choice of $Q$, the $q_i$'s in the previous paragraph are all distinct.  It follows that the edges $e_1(q),\dots,e_k(q)$ are distinct and so the set
\[
A_q(w):=\{e_1(q),\dots,e_k(q)\}\subseteq E
\]
has exactly $|w|$ elements, and for every $\varepsilon\in\Omega$, we have
\begin{equation}\tag{2b}
\prod_{i=1}^{k}\varepsilon\bigl(e_i(q)\bigr)=\prod_{e\in A_q(w)}\varepsilon(e).
\end{equation}

For $s\in\{\pm1\}$, set $p(s)=(1+ts)/2$, so that
\[
p(+1)=\frac{1+t}{2},\qquad p(-1)=\frac{1-t}{2},\qquad p(+1)+p(-1)=1,\qquad p(+1)-p(-1)=t .
\]
For $\varepsilon\in\Omega$, set $P(\varepsilon)=\prod_{e\in E}p(\varepsilon(e))$.
Multiply (2a) by $P(\varepsilon)$ and sum over $\varepsilon\in\Omega$; recalling (2b), we have:
\begin{equation}\tag{2c}
\sum_{\varepsilon\in\Omega}P(\varepsilon)\,\ip{\eta}{\rho_\varepsilon(w)\eta}
=\frac{1}{|Q|}\sum_{q\in Q}\ \sum_{\varepsilon\in\Omega}P(\varepsilon)\prod_{e\in A_q(w)}\varepsilon(e)
=\frac{1}{|Q|}\sum_{q\in Q}t^{|w|}
=t^{|w|}.
\end{equation}
Let
\[
V=\bigoplus_{\varepsilon\in\Omega}\ell^2_\R(Q)=\ell^2_\R(\Omega\times Q),
\qquad
\rho=\bigoplus_{\varepsilon\in\Omega}\rho_\varepsilon,
\qquad
\zeta=\bigoplus_{\varepsilon\in\Omega}\sqrt{P(\varepsilon)}\,\eta\in \ell^2_\R(\Omega\times Q) .
\]
For $u\in \F$, $\rho(u)$ is a signed permutation matrix with respect to the basis $(\delta_{(\varepsilon,q)})$, whence we have a group homomorphism $\rho\colon\F\to B_{|\Omega||Q|}$.
Since each $\eta$ is a unit vector in $\ell^2_\R(Q)$, we have
\[
\|\zeta\|^2=\sum_{\varepsilon}P(\varepsilon)\,\|\eta\|^2=1 .
\]
For every reduced word $w$ with $|w|\le L$, (2c) gives
\[
\ip{\zeta}{\rho(w)\zeta}=\sum_{\varepsilon\in\Omega}P(\varepsilon)\,\ip{\eta}{\rho_\varepsilon(w)\eta}=t^{|w|}.
\]

By (G3), $[G_j:G_m]<\infty$.
Let $\pi$ be the left translation action of $G_j$ on $\ell^2_\R(G_j/G_m)$, given by $\pi(g)\,\delta_{hG_m}=\delta_{ghG_m}$; it is a homomorphism into $S_{[G_j:G_m]}\subseteq B_{[G_j:G_m]}$.
Set
\[
W=V\otimes\ell^2_\R(G_j/G_m),
\qquad
d=\dim W=|\Omega|\,|Q|\,[G_j:G_m],
\qquad
\sigma(g)=\rho\bigl(r(g)\bigr)\otimes\pi(g).
\]
With respect to the product basis $(\delta_{(\varepsilon,q)}\otimes\delta_c)$, each $\sigma(g)$ is a signed permutation matrix and
so we have a homomorphism $\sigma\colon G_j\to B_d$.

Let $\xi=\zeta\otimes\delta_{G_m}$, a unit vector in $W$.
For $g\in S$, the reduced word $r(g)$ has length at most $L$.
Also $\ip{\delta_{G_m}}{\delta_{gG_m}}=\mathbf1_{G_m}(g)$.
By (2c), we have
\[
\ip{\xi}{\sigma(g)\xi}
=\ip{\zeta}{\rho\bigl(r(g)\bigr)\zeta}\cdot\ip{\delta_{G_m}}{\delta_{gG_m}}
=t^{|r(g)|}\,\mathbf1_{G_m}(g)
=f_m(g),
\]
as desired.
\end{proof}

On the other hand, we can relate the matrix coefficients of the previous paragraph to commutators with symmetries as follows.  First, let $K_d$ denote the group generated by involutions $z,h_1,\ldots,h_d$ subject to the relations that $z$ is central and $h_jh_i=zh_ih_j$ for all distinct $i,j=1,\ldots,d$.  There is a natural action of $B_d$ on $K_d$:  a signed
permutation $P$ determined by the conditions $P e_i=(-1)^{\nu_i}e_{\pi(i)}$ acts on $K_d$ by fixing $z$ and mapping $h_i$ to
$z^{\nu_i}h_{\pi(i)}$.

\begin{lemma}\label{lem:cliff}
Let $G$ be a group and $\sigma:G\to B_d$ a homomorphism. In $L(K_d\rtimes_\sigma
G)$, any real unit vector $\xi\in\mathbb R^d$ determines a symmetry $v\in L(K_d)$ for which, given any $y\in \mathbb C G$, we have
\begin{equation}\label{eq:cliff}
 \|[v,y]\|_2^2=\sum_g |\widehat y(g)|^2
       \bigl(1-\langle\xi,\sigma(g)\xi\rangle\bigr).
\end{equation}
\end{lemma}
\begin{proof}
In $L(K_d)$, set $p=(1-\lambda(z))/2$ and $c_i=p\lambda(h_i)$.  It is straightforward to see that $p$ is a projection and each $c_i$ is self-adjoint.  Moreover, recalling that $z$ is central in $K_d$, we have that
$c_i^2=p$ and $c_i c_j=-c_j c_i$ for $i\ne j$. These facts imply that $\tau(c_i c_j)=\delta_{ij}/2$. 

For $\eta\in\mathbb
R^d$, write $s_\eta=\sum_i\eta_i c_i$. Since $\xi$ is a unit vector, we see that $s_\xi^2=p$.  Since $\xi$ has real coordinates, we also see that $s_\xi$ is self-adjoint.  Moreover, it is straightforward to verify that $v:=1-p+s_\xi\in L(K_d)$ is a symmetry.

We extend the action of $G$ on $K_d$ to all of $L(K_d)$ by declaring, for $g\in G$ and $a\in L(K_d)$, that $\sigma(g)(a):=\lambda(g)a\lambda(g)^*$. Note that $\sigma(g)(p)=p$ for all $g\in G$.  Moreover, $\sigma(g)(s_\xi)=s_{\sigma(g)\xi}$. It follows that $\tau(v\,\sigma(g)(v))=\tfrac12+\tfrac12\langle\xi,\sigma(g)\xi\rangle.$  
For $g\in G$, set $\Delta_g:=v-\sigma(g)(v)\in L(K_d)$.  Note that $[v,\lambda(g)]=v\lambda(g)-\lambda(g)v=v\lambda(g)-\sigma(g)v\lambda(g)=\Delta_g\lambda(g)$.
Since $v$ and $\sigma(g)v$ are symmetries, we have
$$\|[v,\lambda(g)]\|_2^2=\|\Delta_g\lambda(g)\|_2^2=\|\Delta_g\|_2^2=2-2\tau(v\sigma(g)(v))=1-\langle \xi,\sigma(g)\xi\rangle.$$
For distinct $g,h\in G$, we have
\[
\tau\bigl((\Delta_h\lambda(h))^*\,\Delta_g\lambda(g)\bigr)
=\tau\bigl(\lambda(h)^*\Delta_h^*\Delta_g\lambda(g)\bigr)
=\tau\bigl(\Delta_h^*\Delta_g\,\lambda(gh^{-1})\bigr)
=0,
\]
where the last equality uses the fact that elements of $L(K_d)$ are orthogonal to $\lambda(G\setminus \{e\})$.  Consequently, for any $y\in \mathbb{C}G$, we have
\[
\|[v,y]\|_2^2
=\sum_{g,h}\overline{\widehat y(h)}\,\widehat y(g)\,\tau\bigl((\Delta_h\lambda(h))^*\,\Delta_g\lambda(g)\bigr)
=\sum_g|\widehat y(g)|^2\,\|\Delta_g\lambda(g)\|_2^2
=\sum_g|\widehat y(g)|^2\bigl(1-\ip{\xi}{\sigma(g)\xi}\bigr),
\]
yielding the desired result.
\end{proof}

The preceding two lemmas suggest the following ``catch your tail'' construction of a group satisfying the conclusion of Theorem \ref{thm:main}.  Set $G_0:=\F$ (in order to satisfy condition (G1)). Inductively assuming that $G_n$ has been defined and is finitely generated, form the finite product
\[
 H_n:=\prod_{1\le d\le n+1}\ \prod_{\sigma\in\operatorname{Hom}(G_n,B_d)}K_d.
\]
We set $G_{n+1}:=H_n\rtimes G_n$, where, on the factor indexed by $(d,\sigma)$, we assume that $G_n$ acts via $\sigma$.  Note that $G_{n+1}$ is indeed finitely generated.
We identify $G_n$ with a subgroup of $G_{n+1}$ in the usual way and set $\Gamma:=\bigcup_nG_n$.  Noting that there is a canonical retraction $G_{j+1}\to G_j$, we obtain the compatible sequence of retractions $r_j:\Gamma\to G_j$.  We set $r:=r_0$; it follows that condition (G2) is satisfied.

Since $[G_{n+1}:G_n]=|H_n|$, condition (G3) holds.   Moreover, since the kernel
$N_{n+1}$ of $r|_{G_{n+1}}$ fits into a split extension of $N_n$ by
$H_n$, we have $[G_j:G_m]<\infty$ for $j\ge m$,
$G_j=N_j\rtimes\F$, and $N_j$ is finite, yielding condition (G4).

For any $\sigma:G_j\to B_d$, the group
$K_d\rtimes_\sigma G_j$ occurs in $\Gamma$ over the given copy of $G_j$. Indeed, take any
$n\ge j$ with $d\le n+1$ and the factor of $H_n$ indexed by $\sigma\circ r_j|_{G_n}$.
These occurrences can be taken at arbitrarily late stages.  By Lemmas \ref{lem:model} and \ref{lem:cliff}, we have that the sequence $(f_m)_{m\in \mathbb{N}}$ satisfies the assumptions of Proposition \ref{prop:sufficient}.

It remains to note that $\Gamma$ is residually finite and ICC.  For residual finiteness, given that there are retractions $r_j:\Gamma\to G_j$, it suffices to show that each $G_j$ is residually finite. The retraction to $\F$ detects an element with
nontrivial free component in a finite quotient of $\F$. To detect a nontrivial element of
$N_j$, use the finite quotient
$N_j\rtimes\operatorname{im}(\F\to\operatorname{Aut}(N_j))$.

To verify ICC, fix $e\ne g\in G_j$ and choose a finite
quotient detecting it. The regular permutation action of this quotient gives
$\sigma:G_j\to S_d\subseteq B_d$ for which $\sigma(g)$ moves a coordinate. In every sufficiently late
occurrence of $K_d$, $g$ therefore moves some $h_i$. The conjugate $h_i g h_i^{-1}$
belongs to $G_{n+1}\setminus G_n$ since its $H_n$ component is nonidentity. Distinct
such stages give distinct conjugates.

This completes the construction of the group satisfying the conclusion of Theorem \ref{thm:main}.

\section{Proof of Theorem \ref{thm:cartan}}

In this section, we prove Theorem \ref{thm:cartan}.
By the dynamical characterization of the Haagerup property due to Cherix, Cowling, Jolissaint, Julg and Valette \cite[Theorem~2.2.2]{cherix2001groups}, $H$ admits a mixing, pmp action on a standard probability space $(Y,\nu)$ with asymptotically invariant sets.
As in \cite[proof of Theorem~B, (i) implies (ii)]{danilenko2021haagerup}, we may take these to be sets $B_m\subset Y$ with $\nu(B_m)=1/2$ for each $m$; asymptotic invariance means that $\lim_m \nu(gB_m\triangle B_m)=0$ for each $g\in H$.  By replacing $Y$ by $Y\times [0,1]^H$, the action by its product with the Bernoulli shift, and the sets $B_m$ with their product with $[0,1]^H$, we may assume that the action is essentially free. 

Let $X=Y^{\mathbb{N}}$, equipped with the product measure $\mu$ and the diagonal action $\alpha$ of $H$.  Note that the action on $X$ is free and mixing.  As in the statement of the theorem, set $D=L^\infty(X)$.  It is standard fare that then $N_X$ is a II$_1$ factor with Cartan subalgebra $D$; indeed, this holds for every free, ergodic pmp action of a countable group on a nonatomic standard probability space.  

Although it is also standard that $A$ is maximal abelian in $\mathcal M$, we recall the proof for the sake of the reader.
Since $D'\cap N_X=D$, the closed convex hull of the $D$-unitary conjugates of any $b\in N_X$ contains $E_D(b)$, so
\[
\|b-E_D(b)\|_2\le\sup_{w\in\mathcal{U}(D)}\|[b,w]\|_2 .
\]
Given $x=(x_n)_{\mathcal{U}}\in A'\cap \mathcal M$, choose $w_n\in \Unit(D)$ with $\|[x_n,w_n]\|_2\ge\frac12\|x_n-E_D(x_n)\|_2$.
Then $w=(w_n)_{\mathcal{U}}\in A$, and $[x,w]=0$ gives $\lim_{\mathcal{U}}\|x_n-E_D(x_n)\|_2=0$, that is, $x=(E_D(x_n))_{\mathcal{U}}\in A$.

Finally, we note that $H$ normalizes $A$ and acts freely on it.  Indeed, each $u_g$ normalizes $A$ and induces the coordinatewise ultrapower action, still denoted $\alpha_g$.
Let $d\in D$ be an essentially injective bounded real function.
For $g\ne e$, freeness on $X$ means that $d-\alpha_g(d)$ is nonzero almost everywhere, so its support projection in $D$ is $1$.
It remains $1$ in $A$ because the diagonal embedding $D\subset A$ is normal.
Hence a projection $p\in A$ with $pa=p\alpha_g(a)$ for all $a\in A$ satisfies $p(d-\alpha_g(d))=0$, and therefore $p=0$.

We now define the functions that will be the representatives of the symmetries in the conclusion of the theorem.  Define $s_m:Y\to [-1,1]$ by $s_m:=2\cdot 1_{B_m}-1$ and define $k_m:H\to [-1,1]$ by
\[
k_m(g):=\int_Y s_m\,(g\cdot s_m)\,d\nu=1-2\nu(gB_m\triangle B_m).
\]
Note that $k_m(g)\to1$ for each fixed $g\in H$ by asymptotic invariance.
For fixed $m$, mixing gives $k_m(g)\to\bigl(\int_Y s_m\,d\nu\bigr)^2=0$ as $g\to\infty$, whence $k_m\in c_0(H)$.  Let $s_m^{(j)}\in D$ be the function which applies $s_m$ to the $j^{\text{th}}$ coordinate.  

We need one preliminary calculation before finishing the proof of the theorem.  Given a finite sum $y=\sum_g b_g
u_g\in N_X$ whose coefficients depend on finitely many coordinates, choose $j$ outside their
union. Note then that the $g$-coefficient of $[s_m^{(j)},y]$ is $b_g(s_m^{(j)}-\alpha_g(s_m^{(j)}))$. Both
$s_m^{(j)}$ and $\alpha_g(s_m^{(j)})$ depend only on coordinate $j$, whence
\begin{equation}\label{eq:cartan-detect}
     \|[s_m^{(j)},y]\|_2^2
        =\sum_g\int_X |b_g|^2 |s_m^{(j)}-\alpha_g(s_m^{(j)})|^2\,d\mu
        =2\sum_g\|b_g\|_2^2(1-k_m(g)).
\end{equation}

We can now establish the conclusion of the theorem.  Fix $x\in \mathcal{M}$ and write $x-E_{P_H}(x)=(x_n)_\U$ and set
$a_{n,g}=E_D(x_nu_g^*)$. For each fixed $g\in H$, orthogonality to $Au_g\subset P_H$ gives
\[
    (a_{n,g})_{\U}=E_A\bigl((x-E_{P_H}(x))u_g^*\bigr)=0.
\]
Consequently
$\lim_{\U}\|a_{n,g}\|_2=0$. By Parseval's inequality, $\sum_g\|a_{n,g}\|_2^2=\|x_n\|_2^2$ is bounded.
Recalling that $|k_m|\in c_0(H)$, for each $m\in \mathbb{N}$, the same argument as in the proof of Proposition \ref{prop:sufficient} gives
\[
     \lim_{\U}\sum_g |k_m(g)|\,\|a_{n,g}\|_2^2=0.
\]
Moreover, the same argument as in the proof of Proposition \ref{prop:sufficient} gives a sequence $(m(n))_{n\in \mathbb{N}}$ with $\lim_\U m(n)=\infty$ for which the above display still holds when replacing $m$ by $m(n)$.

Choose finite sums $y_n=\sum_g b_{n,g}u_g\in N_X$, where each $b_{n,g}$ depends on only finitely many coordinates, such that
$\|x_n-y_n\|_2<1/(n+1)$.  Cauchy-Schwarz and Parseval
give
\[
 \left|\sum_g |k_{m(n)}(g)|\bigl(\|a_{n,g}\|_2^2-\|b_{n,g}\|_2^2\bigr)\right|
 \le (\|x_n\|_2+\|y_n\|_2)\|x_n-y_n\|_2.
\]
In particular, it follows that
$$\lim_\U \sum_g |k_{m(n)}(g)|\|b_{n,g}\|_2^2=0.$$ 
Choose
$j(n)$ outside all coordinates used by each $b_{n,g}$ and set $v_n=s_{m(n)}^{(j(n))}$.
For each fixed $g\in H$, Formula~\eqref{eq:cartan-detect} above yields
\[
   \|[v_n,u_g]\|_2^2=2(1-k_{m(n)}(g))\longrightarrow_{\U}0.
\]
Thus $v=(v_n)_{\U}$ is a symmetry in $H'\cap A$. Formula~\eqref{eq:cartan-detect} also yields that
$\lim_{\U}\|[v_n,y_n]\|_2^2=2\lim_{\U}\|x_n\|_2^2$. Once again, replacing $y_n$ by $x_n$ costs at
most $2/(n+1)$ in commutator norm, so $\lim_\U \|[v_n,x_n]\|_2^2=2\lim_\U \|x_n\|_2^2$, whence $$\|[v,x]\|_2^2=\|[v,x-E_{P_H}(x)]\|_2^2=\lim_\U \|[v_n,x_n]\|_2^2=2\lim_\U \|x_n\|_2^2=2\|x-E_{P_H}(x)\|_2^2,$$ yielding the desired equality.

\section{Proof of Theorem \ref{thm:popamodeltheory}}

In this section, we prove Theorem \ref{thm:popamodeltheory} as a consequence of the following result:

\begin{theorem}\label{thm:bcmodel}
Suppose that $M$ is a separable II$_1$ factor such that $\Bu(M)=M$.  Further suppose that there is a \emph{downward $\Sigma_2$-embedding} $j:M\hookrightarrow R^\U$.  Then $M\cong R$.
\end{theorem}

Here, an embedding $j:M\hookrightarrow N$ between tracial von Neumann algebras is said to be \emph{downward $\Sigma_2$} if, given any nonnegative quantifier-free formula $\varphi(x,y,z)$ and parameters $a\in M$, if $\inf_x\sup_y \varphi(x,y,j(a))^N=0$, then $\inf_x\sup_y \varphi(x,y,a)^M=0$.  In \cite[Proposition 2.7]{goldbring2020properties}, the existence of a downward $\Sigma_2$-embedding $j:M\hookrightarrow N^\U$ is shown to be equivalent to the fact that whenever $\sigma$ is an $\exists_3$-sentence for which $\sigma^M=0$, then $\sigma^N=0$ as well.  In particular, Theorem \ref{thm:bcmodel} implies Theorem \ref{thm:popamodeltheory}.  In fact, Theorem \ref{thm:bcmodel} implies the following stronger form of Theorem \ref{thm:popamodeltheory}:

\begin{corollary}
Suppose that $M$ is a separable II$_1$ factor such that $\Bu(M)=M$ and such that $M$ and $R$ have the same three-quantifier theory.  Then $M\cong R$.
\end{corollary}

\subsection{A universal formula expressing spectral gap}

We begin with some preparation.  Suppose that $N$ is a tracial von Neumann algebra.  For a unitary $u\in N$, define $\Ad u:L^2(N)\to L^2(N)$ by $\Ad  u(\xi)=u\xi u^*$, which is a unitary operator on $L^2(N)$ whose adjoint is $\Ad u^*$.  For a pair $\vec u=(u_1,u_2)$ of unitaries from $N$, define $\Delta_{\vec u}:L^2(N)\to L^2(N)$ by $\Delta_{\vec u}=\sum_{j=1}^2 (2I-\Ad u_j -\Ad u_j^*)$.  Note that $0\leq \Delta_{\vec u}\leq 8$.  For $y\in N$, we have $$\Delta_{\vec u}y=4y-\sum_{j=1}^2 (u_jyu_j^*+u_j^*yu_j).$$    

In what follows, we let $Y$ denote a variable ranging over the operator norm unit ball and $\vec U$ a pair of variables ranging over unitaries.  Consider the formula $\theta(Y,\vec U)$ given by $\theta(Y,\vec U):=\left(\sum_{j=1}^2 \|[U_j,Y]\|_2^2\right)^{1/2}$.  For a unitary $u\in N$ and $\xi\in L^2(N)$, we have 
$$\langle (2-\Ad u-\Ad u^*)\xi,\xi\rangle=2\|\xi\|^2-2\Re \langle u\xi u^*,\xi\rangle=\|u\xi u^*-\xi\|^2=\|u\xi-\xi u\|^2.$$  Consequently, for $y\in N_1$, we have that $\langle \Delta_{\vec u}y,y\rangle=(\theta(y,\vec u)^2)^N$.

Let $\varphi(\vec U)$ be the formula given by $\varphi(\vec U)=\sup_Y (\frac{1}{2}\theta(Y,\vec U)^2\dminus \|\Delta_{\vec U}Y\|_2^2)$.  Here, we abuse notation and write $\Delta_{\vec U}Y$ for the term $4Y-\sum_{j=1}^2 (U_jYU_j^*+U_j^*YU_j)$.

The next lemma shows that $\varphi$ expresses that the operator $\Delta_{\vec u}$ has spectral gap:
\begin{lemma}
For a pair $\vec u$ of unitaries from $N$, the following are equivalent:
\begin{enumerate}
    \item $\varphi(\vec u)^N=0$.
    \item $\Delta_{\vec u}^2\geq \frac{1}{2}\Delta_{\vec u}$.
    \item $\sigma(\Delta_{\vec u})\subseteq \{0\}\cup [\frac{1}{2},8]$.
\end{enumerate}
\end{lemma}

\begin{proof}
Since $\|\Delta_{\vec u}y\|_2^2=\langle \Delta_{\vec u}^2y,y\rangle$, it follows that $\varphi(\vec u)^N=0$ states that $\langle (\Delta_{\vec u}^2-\frac{1}{2}\Delta_{\vec u})y,y\rangle \geq 0$ for $y\in N_1$, from which it follows that $\Delta_{\vec u}^2\geq \frac{1}{2}\Delta_{\vec u}$; this proves the equivalence of (1) and (2).  The equivalence of (2) and (3) follows from the spectral theorem. 
\end{proof}

For a pair $\vec u=(u_1,u_2)$ of unitaries from $N$, set $C_{\vec u}:=C_{\vec u,N}:=\{u_1,u_2\}'\cap N$.

\begin{lemma}\label{lem:kernellemma}
We have that $\ker(\Delta_{\vec u})=L^2(C_{\vec u})$.
\end{lemma}

\begin{proof}
First note that, for $\xi\in L^2(N)$, since $\Delta_{\vec u}\geq 0$, we have $\Delta_{\vec u}\xi=0$ if and only if $\langle \Delta_{\vec u}\xi,\xi\rangle =0$ if and only if $u_j\xi=\xi u_j$ for $j=1,2$.  Consequently, the inclusion $L^2(C_{\vec u})\subseteq \ker \Delta_{\vec u}$ is clear.  Conversely, suppose that $\xi$ commutes with both $u_1$ and $u_2$.  View $\xi$ as a closed, densely defined operator affiliated with $N$ with polar decomposition $\xi=w|\xi|$.  Uniqueness of the polar decomposition applied to $u_j\xi u_j^*$ gives $u_jwu_j^*=w$ and $u_j|\xi|u_j^*=|\xi|$.  It follows that $w$ and all spectral projections of $|\xi|$ lie in $C_{\vec u}$.  Set $\xi_n:=w|\xi|1_{[0,n]}(|\xi|)$; it follows that $\xi_n\in C_{\vec u}$ and $\xi_n\to \xi$ in $L^2(N)$, whence $\xi\in L^2(C_{\vec u})$, as desired.  
\end{proof}

\begin{corollary}\label{cor:useufulconsequences}
Suppose that $\varphi(\vec u)^N=0$.  Then:
\begin{enumerate}
    \item For $y\in N_1$, we have $\|y-E_Cy\|_2^2\leq 2(\theta(y,\vec u)^2)^N$.
    \item For $z\in C_{\vec u}'\cap N_1$ and $y\in N_1$, we have $\|[z,y]\|_2\leq 2\sqrt{2}\theta(y,\vec u)^N$. 
\end{enumerate}
\end{corollary}

\begin{proof}
By Lemma \ref{lem:kernellemma}, the spectral projection of $\Delta_{\vec u}$ at $\{0\}$ is the projection onto $L^2(C_{\vec u})$.  Consequently, if $\varphi(\vec u)^N=0$, then $\Delta_{\vec u}\geq \frac{1}{2}$ on the orthogonal complement of $L^2(C_{\vec u})$ and thus, for $y\in N_1$, we have $$\|y-E_{C_{\vec u}}(y)\|_2^2=\langle y-E_{C_{\vec u}}(y),y-E_{C_{\vec u}}(y)\rangle =\langle y-E_{C_{\vec u}}(y),y\rangle\leq 2\langle \Delta_{\vec u}(y-E_{C_{\vec u}}(y)),y\rangle=2\langle \Delta_{\vec u}y,y\rangle,$$ proving (1).  For (2), since $[z,E_{C_{\vec u}}y]=0$, we have
$$\|[z,y]\|_2=\|[z,y-E_{C_{\vec u}}y]\|_2\leq 2\|y-E_{C_{\vec u}}y\|_2\leq 2\sqrt{2}\theta(y,\vec u)^N,$$ where the last inequality used (1).
\end{proof}

The following fact is \cite[Lemma 3.1(1)]{alekseev2026converge}:

\begin{fact}
For every matrix algebra $D=M_d(\C)$, there is a pair $\vec u=(u_1,u_2)$ of unitaries with $\|y-\tau(y)1\|_2^2\leq 2\theta(y,\vec u)^2$ for all $y\in D$.
\end{fact}

Suppose that the unitaries $\vec u=(u_1,u_2)$ are as in the above fact.  Then $\ker \Delta_{\vec u}=\mathbb C1$ and $\Delta_{\vec u}\geq \frac{1}{2}$ on $L^2(D)\ominus \mathbb C1$.  Suppose also that $S$ is a tracial von Neumann algebra.  Then the pair $\vec u\otimes 1=(u_1\otimes 1,u_2\otimes 1)$ in $D\otimes S$ is such that $\Delta_{\vec u\otimes 1}=\Delta_{\vec u}\otimes \operatorname{id}$ on $L^2(D)\otimes L^2(S)$.  It is clear that $\sigma(\Delta_{\vec u\otimes 1})=\sigma(\Delta_{\vec u})\subseteq \{0\}\cup [\frac{1}{2},8]$ and so $\varphi(\vec u\otimes 1)^{D\otimes S}=0$.  We have that $\ker(\Delta_{\vec u\otimes 1})=\mathbb C1\otimes L^2(S)=L^2(1\otimes S)$, so $\{\vec u\otimes 1\}'\cap (D\otimes S)=1\otimes S$ and Corollary \ref{cor:useufulconsequences}(1) implies that $\|y-E_{1\otimes S}(y)\|_2^2\leq 2(\theta(y,\vec u)^2)^{D\otimes S}$ for all $y\in D\otimes S$.

Now take $a_1,\ldots,a_m\in R_1$ and $\varepsilon>0$.  By Kaplansky density, we may take a unital matrix subfactor $D\subseteq R$ and $a_1',\ldots,a_m'\in D_1$ such that $\|a_i-a_i'\|_2\leq \varepsilon$.  Write $R=D\otimes S$ with $S=D'\cap R$, a II$_1$ factor.  By Corollary \ref{cor:useufulconsequences}(2), we have, for $y\in R_1$, that
$$\|[a_i,y]\|_2\leq \|[a_i',y]\|_2+2\|a_i-a_i'\|_2\leq 2\sqrt{2}\theta(y,\vec u\otimes 1)^R+2\varepsilon.$$

For $m\geq 1$, let $\vec A=(A_1,\ldots,A_m)$ denote an $m$-tuple of variables ranging over the unit ball and let $\psi_m(\vec A,\vec U)$ be the formula $\sup_Y(\max_i \|[A_i,Y]\|_2\dminus 2\sqrt{2} \theta(Y,\vec U))$.  Let $\omega_m(\vec A,\vec U)$ be the formula $\max(\varphi(\vec U),\psi_m(\vec A,\vec U))$ and
let $\sigma_m$ be the sentence $\sup_{\vec A} \inf_{\vec U} \omega_m(\vec A,\vec U)$.  The above discussion proves the following:

\begin{proposition}
For each $m\geq 1$, we have that $\sigma_m^R=0$.
\end{proposition}

\subsection{Proof of Theorem \ref{thm:bcmodel} (modulo two black boxes)}

Suppose that $\Bu(M)=M$ and $j:M\hookrightarrow R^\U$ is a downward $\Sigma_2$-embedding.  For simplicity, we may assume that $M\subseteq R^\U$ and $j$ is the inclusion.  In order to show that $M\cong R$, it suffices to show that $M$ is semidiscrete.  In order to do that, it suffices to do the following:  for each finite tuple $\vec a=(a_1,\ldots,a_m)$ from $M_1$ and $\varepsilon\in (0,1)$, we show that there is a ucp map $\Phi:M\to M$ that factors through a finite-dimensional algebra and such that $\max_i\|\Phi(a_i)-a_i\|_2\leq \varepsilon$.

Since $\sigma_m^{R^\U}=\sigma_m^R=0$, we have that $(\inf_u\omega_m(a,u))^{R^\U}=0$.  Since $\omega_m$ is equivalent to a universal formula and the inclusion is downward $\Sigma_2$, we have that $(\inf_{\vec U}\omega_m(\vec a,\vec U))^{M}=0$.  (Note that taking the infimum over the quantifier-free definable set of unitaries does not present a problem in terms of quantifier-complexity.)  Given a sufficiently small $\delta>0$ (to be chosen later), let $\vec u=(u_1,u_2)$ be a pair of unitaries from $M$ such that $(\omega_m(\vec a,\vec u))^M<\delta$.  Quoting downward $\Sigma_2$ one more time, we have that $( \omega_m(\vec a,\vec u))^{R^\U}<\delta$.

Write $a_i=(a_{i,n})_\U$ and $u_j=(u_{j,n})_\U$, $i=1,\ldots,m$, $j=1,2$.  Writing $\vec a_n=(a_{1,n},\ldots,a_{m,n})$ and $\vec u_n=(u_{1,n},u_{2,n})$, for $\U$-almost all $n$, we have that $\omega_m(\vec a_n,\vec u_n)^R<\delta$.

In the next subsection, we will prove the following:

\begin{proposition}\label{prop:blackbox1}
For each $m\geq 1$ and $\eta>0$, there is $\delta>0$ with the following property:  for a tuple $\vec a\in R_1^m$ and a pair of unitaries  $\vec u$ from $R$ satisfying $\omega_m(\vec a,\vec u)^R<\delta$, there is a finite-dimensional unital $*$-subalgebra $A\subseteq R$ such that:
\begin{enumerate}
    \item $\max_i d(a_i,A_1)\leq \eta$
    \item $\|[z,y]\|_2\leq 2\sqrt{2}\theta(y,\vec u)^R+\eta$ for all $z\in A_1$ and $y\in R_1$.
\end{enumerate}
\end{proposition}

Returning to the proof of Theorem \ref{thm:bcmodel}, take $\eta>0$ sufficiently small (to be determined later) and apply Proposition \ref{prop:blackbox1} to the $\U$-large set of $n$ for which $\omega_m(\vec a_n,\vec u_n)^R<\delta$, yielding finite-dimensional unital $*$-subalgebras $A_n\subseteq R$; for the remaining $\U$-small set of $n$, set $A_n:=\mathbb{C}1$.  Set $A:=\prod_\U A_n\subseteq R^\U$.  It follows that:
\begin{enumerate}
    \item[(i)] $d(\vec a,A_1)\leq \eta$, and
    \item[(ii)] $\|[z,y]\|_2\leq 2\sqrt{2}\theta(y,\vec u)^{R^\U}+\eta$ for all $z\in A_1$ and $y\in R^\U_1$.
\end{enumerate}

Write $A=pA\oplus (1-p)A$, where $p$ is a central projection of $A$ for which $pA$ is diffuse and $(1-p)A$ is atomic.  We would like to establish the following:

\

\noindent \textbf{Claim:}  $\tau(p)\leq \eta^2$.

\

Suppose, for the moment, that the claim has been established.  We explain how to finish the proof of Theorem \ref{thm:bcmodel}.  Write $(1-p)A=\bigoplus_k f_kA$, where each $f_k$ is a projection satisfying $f_k\leq 1-p$ and $f_kA\cong M_{d_k}(\mathbb C)$ for some integer $d_k$.  Choose $N_0$ such that $q:=f_0+\cdots+f_{N_0}$ satisfies $\tau(1-p-q)<\eta^2$; note then that $\tau(1-q)<2\eta^2$ by the claim.  Set $D:=qA\oplus \mathbb{C}(1-q)$, which is a unital, finite-dimensional $*$-subalgebra of $R^\U$.  We claim that $d(a_i,D)<(2+\sqrt{2})\eta$ for each $i=1,\ldots,m$.  Indeed, by (i), we may take $z_i\in A_1$ such that $d(a_i,z_i)<2\eta$.  But then $\|z_i-qz_i\|_2\leq \|1-q\|_2=\tau(1-q)^{1/2}<\sqrt{2}\eta$, whence $d(a_i,qz_i)<(2+\sqrt{2})\eta$.  Since $qz_i\in D$, we obtain the desired result.

Finally, let $\Phi:M\to M$ be given by $\Phi:=(E_M|D)\circ (E_D|M)$.  Note that $\Phi$ is a ucp map that factors through the finite-dimensional algebra $D$.  Moreover, since $E_M(a_i)=a_i$ and $E_M$ is $\|\cdot\|_2$-contractive, we have
$$\|\Phi(a_i)-a_i\|_2=\|E_M(E_D(a_i)-a_i)\|_2\leq (2+\sqrt{2})\eta.$$  Consequently, choosing $\eta$ sufficiently small so that $(2+\sqrt{2})\eta<\varepsilon$, the theorem is proven.

It remains to prove the claim.  We consider the diffuse algebra $pA$ whose unit is $p$, equipped with the trace $\tau(\cdot)/\tau(p)$.  Since it is diffuse, it contains a haar unitary $w_0$.  The powers $w_0^k$ of $w_0$ are orthogonal in $L^2(R^\U)$ and $\|w_0^k\|_2=\tau(p)^{1/2}$ for each $k$.  Since a bounded orthogonal sequence in a Hilbert space tends weakly to $0$, we have that, for each finite $F\subseteq M_1$ and each $\varepsilon>0$, there is some $k$ such that $|\tau(x^*w_0^k)|<\varepsilon$ for all $x\in F$.

View $(R^\U,A)$ as a two-sorted structure (where the second sort is restricted to its operator norm unit ball); since $(R^\U,A)=\prod_\U (R,A_n)$, it is countably saturated.  Let $(m_i)_{i\in \mathbb{N}}$ be a countable dense subset of $M_1$.  Consider the following set of conditions in this two-sorted language, where $w$ is a variable over the subalgebra sort:
$$\{\max(\|w^*w-p\|_2,\|ww^*-p\|_2)=0\}\cup\{|\tau(m_i^*w)|=0 \ : \ i\in \mathbb{N}\}.$$  The previous paragraph shows that this set is approximately finitely satisfiable, so by countable saturation, there is $w\in A$ that realizes this set of conditions, that is, $w^*w=ww^*=p$ and $E_Mw=0$.  It follows that $\tau(p)^{1/2}=\|w\|_2=\|w-E_Mw\|_2$.  \emph{If} we could establish that $\|z-E_Mz\|_2\leq \eta$ for all $z\in A_1$, we would be finished.

Towards this end, set $B:=M'\cap R^\U$ and note that, for $z\in A_1$, we have
$$\|z-E_{B'\cap R^\U}(z)\|_2\leq \sup_{u\in \Unit(B)}\|[z,u]\|_2\leq \eta,$$
where the latter inequality uses (ii) above.  \emph{If} $B'\cap R^\U=M$, that is, if $(M'\cap R^\U)'\cap R^\U=M$, then we have proven the inequality that we desire.  In other words, we want to know that $M$ equals its own relative bicommutant \emph{as computed in $R^\U$}; all we are assuming in the theorem (an assumption we have yet to use by the way) is that $M$ equals its own relative bicommutant \emph{as computed in $M^\U$}.  Nevertheless, the one equality does indeed imply the other under the standing assumption that the inclusion $M\subseteq R^\U$ is downward $\Sigma_2$, a fact that we prove in Subsection \ref{subsec:secondblackbox}:

\begin{proposition}\label{prop:blackbox2}
Suppose that $M\subseteq N$ are tracial von Neumann algebras such that $M$ is separable and $N$ is countably saturated.  Further suppose that the inclusion is downward $\Sigma_2$ and that $\Bu(M)=M$.  Then $(M'\cap N)'\cap N=M$.
\end{proposition}

Modulo the two black boxes Propositions \ref{prop:blackbox1} and \ref{prop:blackbox2}, this completes the proof of Theorem \ref{thm:bcmodel}.  The latter proposition is proven by a fairly straightforward saturation argument; the proof of the former proposition is more delicate.

\subsection{Proof of Proposition \ref{prop:blackbox1}}

The proof of Proposition \ref{prop:blackbox1} proceeds by contradiction:  suppose that the proposition is false for some $m\geq 1$ and some $\eta>0$.  Consequently, for every $n$, there are sequences $\vec a_n\in (R_1)^m$ and pairs of unitaries $\vec u_n=(u_{1,n},u_{2,n})$ from $R$ such that $\omega_m(a_n,u_n)^R<1/(n+1)$ and yet there is no finite-dimensional algebra satisfying the two conditions in the conclusion of the proposition.  Set $a_i:=(a_{i,n})_\U\in R^\U$ and $u_j:=(u_{j,n})_\U$.  It follows that $\omega_m(\vec a,\vec u)^{R^\U}=0$.

We first seek to find ``better'' representatives of $a_i$ and $u_j$.  More precisely, for each $n$, let $D_n$ be a unital matrix subalgebra of $R$ such that $\max_i d(a_{i,n},D_n),\max_j d(u_{j,n},D_n)< 1/(n+1)$ and take contractions $a_{i,n}'\in D_n$ and unitaries $u_{j,n}'\in D_n$ such that $\|a_{i,n}-a_{i,n}'\|_2<1/(n+1)$ and $\|u_{j,n}-u_{j,n}'\|_2<1/(n+1)$.  Since $a_i=(a_{i,n}')_\U$ and $u_j=(u_{j,n}')_\U$, we might as well assume that each $a_{i,n},u_{j,n}\in D_n$ and so $a_i,u_j\in P:=\prod_\U D_n$.  Let $S_n:=D_n'\cap R$, so that $R= D_n\otimes S_n$ and $R^\U=\prod_\U (D_n\otimes S_n)=:U$ with $P$ identified with a subalgebra of $U$ via the identification of $D_n$ with $D_n\otimes 1$.  

Since $\varphi(\vec u)^U=0$ and $\varphi$ is universal, we also have $\varphi(\vec u)^P=0$.  It follows that $\Delta_{\vec u}$ has spectral gap when viewed as an operator on both $L^2(P)$ and $L^2(U)$, with kernels $L^2(C_P)$ and $L^2(C_U)$ respectively, where $C_P:=\{u_1,u_2\}'\cap P$ and $C_U:=\{u_1,u_2\}'\cap U$.  By \cite[Theorem B]{alekseev2026spectral}, there are unital $*$-subalgebras $C_n\subseteq D_n$ such that $C_P=\prod_\U C_n$.

The majority of the proof of the proposition goes into proving the following:

\

\noindent \textbf{Claim 1:}  $C_U=\prod_\U (C_n\otimes S_n)$.

\

Let us temporarily assume that the claim is correct and show how to complete the proof of the proposition.  The claim implies that $$C_U'\cap U=\left(\prod_\U C_n\otimes S_n\right)'\cap \prod_\U (D_n\otimes S_n)=\prod_\U ((C_n'\cap D_n)\otimes 1).$$
Set $A_n:=C_n'\cap D_n$, so that $C_U'\cap U=\prod_\U A_n$.  Since $\psi_m(\vec a,\vec u)^\U=0$, for every $y\in (C_U)_1$, we have $\theta(y,\vec u)^\U=0$ and thus $[a_i,y]=0$ for $i=1,\ldots,m$.  It follows that each $a_i\in C_U'\cap U=\prod_\U A_n$, so we can write $a_i=(z_{i,n})_\U$ with each $z_{i,n}\in A_n$.  Consequently $\lim_\U \|a_{i,n}-z_{i,n}\|_2=0$ and so $\lim_\U d(a_{i,n},(A_n)_1)=0$.

Since $\varphi(\vec u)^U=0$, we have that $\|[z,y]\|_2\leq 2\sqrt{2}\theta(y,\vec u)^U$ for all $z\in (C_U'\cap U)_1=\prod_\U (A_n)_1$ by Corollary \ref{cor:useufulconsequences}(2).  Set $\beta_n:=\sup_{z\in (A_n)_1,y\in R_1}(\|[z,y]\|_2-2\sqrt{2}\theta(y,u_n)^R)$.  We claim that $\lim_\U \beta_n=0$.  If, towards a contradiction, $\lim_\U \beta_n=\varepsilon>0$, for $\U$-many $n$, we could find $z_n\in (A_n)_1$ and $y_n\in R_1$ such that $\|[z_n,y_n]\|_2-2\sqrt{2} \theta(y_n,u_n)^R>\varepsilon/2$; setting $z:=(z_n)_\U$ and $y=(y_n)_\U$, we have $\|[z,y]\|_2-2\sqrt{2}\theta(y,u)^U\geq \varepsilon/2$, contradicting the first sentence of this paragraph.

By the previous two paragraphs, for $\U$-many $n$, we have $\max_i d(a_{i,n},(A_n)_1)<\eta$ and $\beta_n<\eta$, contradicting the choice of $\vec a_n$ and $\vec u_n$.

We now work on the proof of Claim 1.  Set $T:=I-\frac{1}{8}\Delta_{\vec u}$, so that $0\leq T\leq 1$, viewed as an operator on both $L^2(P)$ and $L^2(U)$.  Moreover, $\sigma(T)\subseteq \{1\}\cup [0,r]$ with $r:=15/16$ and the eigenspace at $1$ being $\ker \Delta_{\vec u}=L^2(C_P)$ or $L^2(C_U)$, depending on whether we are viewing it as an operator on $L^2(P)$ or $L^2(U)$.  By the spectral theorem, for all $j\in \mathbb{N}$, we have $\|T^j-E_{C_P}\|_{B(L^2(P))}\leq r^j$ and the analogous inequality holding in $B(L^2(U))$.

Set $Q:=\prod_\U (C_n\otimes S_n)\subseteq U$.  To finish the proof, it suffices to show the following:

\

\noindent \textbf{Claim 2:}  For $X\in U$, we have $T^j(X)\to E_Q(X)$ as $j\to \infty$.

Indeed, Claim 2 implies that $E_{C_U}=E_Q$, whence $C_U=Q$, as desired.  To prove Claim 2, set $T_n:=I-\frac{1}{8}\Delta_{u_n}=\frac{1}{2}I+\frac{1}{8}\sum_{k=1}^2 (\Ad u_{k,n}+\Ad u_{k,n}^*)$.  $T_n$ is a convex combination of the identity and four inner automorphisms, so $T_n$ maps $D_n$ into itself and is contractive for both $\|\cdot\|$ and $\|\cdot\|_2$.  In other words, we can view $T_n$ as a linear map $T_n:D_n\to L^2(D_n)$, the former equipped with the operator norm and the latter equipped with the 2-norm.  To emphasize this, we write $\|T_n\|_{\infty\to 2}$ for the operator norm of $T_n$.  For each $j\in \mathbb{N}$, set $V_{j,n}:=T^j_n-E_{C_n}$, so $V_{j,n}:D_n\to L^2(D_n)$.  Note, for a given $j$, that $\lim_\U \|V_{j,n}\|_{\infty\to 2}\leq r^j$.  Indeed, if this were not the case, then there are $\varepsilon>0$ and $x_n\in D_1$ such that $\|V_{j,n}x_n\|_2\geq r^j+\varepsilon$ for $\U$-many $n$.  Set $x:=(x_n)_\U\in P_1$.  Since $T^jx=(T^j_nx_n)_\U$ and $E_{C_P}(x)=(E_{C_n}x_n)_\U$, we have that $\|(T^j-E_{C_P})x\|_2=\lim_\U \|V_{j,n}x_n\|_2\geq r^j+\varepsilon>r^j\|x\|_2$, which is a contradiction.

Now consider $V_{j,n}\otimes \operatorname{id}_{S_n}:D_n\otimes S_n\to L^2(D_n\otimes S_n)$.  \emph{Suppose} we can prove, for each $j\in \mathbb{N}$, that $\|V_{j,n}\otimes \operatorname{id}_{S_n}\|_{\infty\to 2}\leq \sqrt{2}\|V_{j,n}\|_{\infty\to 2}$.  It follows, for any $X_n\in (D_n\otimes S_n)_1$, that $\lim_\U \|(V_{j,n}\otimes \operatorname{id}_{S_n})X_n\|_2\leq \sqrt{2}r^j$.  Setting $X:=(X_n)_\U$ and noting that $E_{C_n}\otimes \operatorname{id}_{S_n}=E_{C_n\otimes S_n}$, we have $\|(T^j-E_Q)(X)\|_2=\|((V_{j,n}\otimes \operatorname{id}_{S_n})(X_n))_\U\|_2\leq \sqrt{2}r^j$, proving the claim.

Thus, to conclude, it suffices to prove the following purely operator-theoretic lemma:

\begin{lemma}
Let $D$ be a finite-dimensional \cstar-algebra with a faithful trace, let $V:D\to L^2(D)$ be a linear map, and let $S$ be any tracial von Neumann algebra.  Then
$$\|V\otimes \operatorname{id}_S:D\otimes S\to L^2(D\otimes S)\|_{\infty\to 2}\leq \sqrt{2}\|V\|_{\infty\to 2}.$$
\end{lemma}

\begin{proof}
The \emph{noncommutative little Grothendieck inequality} (see \cite[Theorem 8.1]{pisier2012grothendieck}) gives states $f,g\in S(D)$ such that, for all $x\in D$, we have
$\|Vx\|_2^2\leq \|V\|^2_{\infty\to 2}(f(x^*x)+g(xx^*)).$  Take $X\in (D\otimes S)_1$.  Choose an orthonormal basis $s_1,\ldots,s_p$ for the finite-dimensional subspace of $S$ generated by the $S$-components of $X$ (with respect to the usual inner product on $S$ induced by the trace).  Write $X=\sum_i x_i\otimes s_i$.  Note that 
$$(\operatorname{id}\otimes \tau_S)(X^*X)=\sum_i x_i^*x_i$$ and 
$$(\operatorname{id}\otimes \tau_S)(XX^*)=\sum_i x_ix_i^*.$$  Since $\operatorname{id}\otimes \tau_S$ is unital and positive and $X^*X,XX^*\leq I$, it follows that both sums are bounded by $1$.  Consequently, we have
$$\|(V\otimes \operatorname{id})X\|_2^2=\sum_i \|Vx_i\|_2^2\leq \|V\|_{\infty\to 2}^2(f(\sum_i x_i^*x_i)+g(\sum_i x_ix_i^*))\leq 2\|V\|_{\infty\to 2}^2,$$
completing the proof of the lemma
\end{proof}

This completes the proof of Claim 2 and thus the proof of Proposition \ref{prop:blackbox1}.
\subsection{Proof of Proposition \ref{prop:blackbox2}}\label{subsec:secondblackbox}

Suppose, towards a contradiction, that the proposition is false, whence there is $x\in ((M'\cap N)'\cap N)\setminus M$.  By subtracting $E_M(x)$, we may suppose that $E_M(x)=0$.  By rescaling, we may also suppose that $\|x\|=1$.  Set $c:=\|x\|_2$.

Let $(m_i)_{i\in \mathbb{N}}$ enumerate a countable dense subset of $M_1$.  

\

\noindent \textbf{Claim:}  For each $k\in \mathbb{N}$, there is $l_k\in \mathbb{N}$ such that, for all $y\in N_1$, we have 
$$\|[x,y]\|_2\leq 2^{-k}+l_k\max_{i\leq l_k}\|[m_i,y]\|_2.$$

\

Suppose that the claim is false, so for each $l\in \mathbb{N}$, there is $y_l\in N_1$ such that $$\|[x,y_l]\|_2>2^{-k}+l\max_{i\leq l}\|[m_i,y_l]\|_2.$$  Since $\|[x,y_l]\|_2\leq 2$, it follows that $\max_{i\leq l}\|[m_i,y_l]\|_2\leq 2/l$.  Consequently, the set of conditions
$$\{2^{-k}\dminus \|[x,Y]\|_2=0\}\cup\{\|[m_i,Y]\|_2=0 \ : \ i\in \mathbb{N}\}$$ is approximately finitely satisfiable in $N$, whence satisfiable in $N$ by countable saturation of $N$.  If $y\in N_1$ satisfies this set of conditions, then $y\in M'\cap N$, whence $[x,y]=0$ since $x\in (M'\cap N)'\cap N$.  This contradicts the fact that $2^{-k}\dminus \|[x,y]\|_2=0$.

For each $K\in \mathbb{N}$, consider the following $\Sigma_2$ formula $\varphi_K$ with parameters in $M$:
$$\inf_V \sup_Y \max\left( \max_{k\leq K}\|[V,Y]\|_2\dminus (2^{-k}+l_k \max_{i\leq l_k}\|[m_i,Y]\|_2),c\dminus \|V\|_2, \max_{i\leq K}|\tau(m_i^*V)|\right).$$
By the claim, this formula evaluates to $0$ in $N$ as witnessed by $x$; since the inclusion $M\subseteq N$ is downward $\Sigma_2$, it evaluates to $0$ in $M$.  Writing $\varphi_K=\inf_V \psi_K(V)$, take $v_K\in M_1$ such that $\psi_K(v_K)^M<1/(K+1)$.  Set $v:=(v_K)_\U\in M^\U$.  First note that $v\in \Bu(M)$.  Indeed, consider $y=(y_K)_\U \in M'\cap M^\U$.  Fix $k\in \mathbb{N}$.  For $K\geq k$, we have 
$$\|[v_K,y_K]\|_2\leq 2^{-k}+l_k\max_{j\leq l_k}\|[m_j,y_K]\|_2+(1/(K+1)).$$  Taking ultralimits, we have
$$\|[v,y]\|_2\leq 2^{-k}+l_k\max_{j\leq l_k}\|[m_j,y]\|_2=2^{-k}.$$  Since $k$ was arbitrary, this establishes that $v\in \Bu(M)$.  By our assumption, $\Bu(M)=M$.  On the other hand, the third conjunct in each $\varphi_K$ forces $E_M(v)=0$, whence $v=0$.  This contradicts the second conjunct stating that $\|v\|_2\geq c$.

\bibliographystyle{plainurl}
\bibliography{reference}
\end{document}